\documentclass[12pt,a4paper]{article}
\usepackage{amsmath}
\usepackage{amssymb}
\usepackage{amsfonts}
\usepackage{comment}
\usepackage{graphicx}
\usepackage{tikz}
\usetikzlibrary{arrows.meta,decorations.markings,calc}
\usepackage{cite}
\newtheorem{thm}{{\bf T}{\footnotesize \bf HEOREM}}
\newtheorem{lm}[thm]{{\bf L}{\footnotesize \bf EMMA}}
\newtheorem{cor}[thm]{{\bf C}{\footnotesize \bf OROLLARY}}
\newtheorem{pro}[thm]{{\bf P}{\footnotesize \bf ROPOSITION}}

\newtheorem{prob}[thm]{{\bf P}{\footnotesize \bf ROBLEM}}

\newtheorem{ex}[thm]{{\bf E}{\footnotesize \bf XAMPLE}}

\newenvironment{Proof}{\noindent {\it Proof.} }{\hbox{\rule{6pt}{6pt}}
\bigskip}
\newenvironment{Proofof}[1]
{\noindent {\it Proof of {#1}.} }{\hbox{\rule{6pt}{6pt}} \bigskip}

\begin{document}
\sloppy
\title{Good orientations of graphs on closed surfaces}

\author{Shohei Koizumi\thanks{Graduate School of Science and Technology, Niigata University,
8050 Ikarashi 2-no-cho, Nishi-ku, Niigata, 950-2181, Japan.
Email: {\tt s-koizumi@m.sc.niigata-u.ac.jp}},
Kazuki Sasajima\thanks{Graduate School of Science and Technology, Niigata University,
8050 Ikarashi 2-no-cho, Nishi-ku, Niigata, 950-2181, Japan.
Email: {\tt f26j004j@mail.cc.niigata-u.ac.jp}},
Yusuke Suzuki\thanks{Department of Mathematics, Niigata University,
8050 Ikarashi 2-no-cho, Nishi-ku, Niigata, 950-2181, Japan.
Email: {\tt y-suzuki@math.sc.niigata-u.ac.jp}}}

\date{}
\maketitle

\begin{abstract}
An orientation of a graph embedded on a closed surface is {\em good} if
incoming edges and outgoing edges appear alternately around each even vertex.
Nakamoto and Suzuki characterized Eulerian graphs on closed surfaces having good orientations
and proposed a conjecture for general graphs.
In this paper, we prove the conjecture, i.e., we characterize not necessarily Eulerian graphs on closed surfaces having good orientations.
We also discuss better orientations, which impose an additional condition on odd vertices, and propose a problem on them.
\end{abstract}


\section{Introduction}
In this paper, we consider finite multigraphs, which may have multiple edges and loops.
For basic terminology not defined here, we refer the reader to \cite{D}.
We denote the vertex set and the edge set of a graph $G$ by $V(G)$ and $E(G)$, respectively.
We denote the degree of $v \in V(G)$, i.e., the number of edges incident to $v$ (with each loop counted twice), by $\deg_G(v)$, or simply by $\deg(v)$ when the graph is clear from the context.
We denote the neighborhood of $v \in V(G)$, i.e., the set of all vertices adjacent to $v$ other than $v$ itself, by $N_G(v)$ or simply $N(v)$.
A vertex $v$ is {\em even} if $v$ has even degree, and {\em odd} otherwise.
We denote the set of even (resp., odd) vertices of $G$ by $V_e(G)$ (resp., $V_o(G)$).
For a set $S\subseteq V(G)$, we denote by $G[S]$ the subgraph of $G$ induced by $S$, i.e., the subgraph of $G$ consisting of the vertices in $S$ and all edges of $G$ whose ends are both in $S$.
A graph $G$ is {\em even} if $V(G)=V_e(G)$.
A connected even graph is {\em Eulerian}.

We consider graphs embedded on closed surfaces, i.e., compact $2$-dimensional manifolds without boundary.
Let $G$ be a graph embedded on a closed surface $F^2$. Each component of $F^2 - G$ is a {\em face} of $G$, and we denote the set of faces of $G$ by $F(G)$.
An embedding of $G$ on $F^2$ is a {\em $2$-cell embedding} if each face is homeomorphic to an open disc.
Throughout the paper, we consider only $2$-cell embeddings, and hence ``a graph embedded on $F^2$'' always means a $2$-cell embedded graph on $F^2$; in particular, such a graph is connected.

A simple closed curve $\gamma$ on a closed surface $F^2$ is {\em trivial} if $\gamma$ bounds a $2$-cell region on $F^2$, and {\em essential} otherwise.
A simple closed curve is {\em $2$-sided} if it has a neighborhood homeomorphic to an annulus, and {\em $1$-sided} if it has a neighborhood homeomorphic to a M\"{o}bius band.
Since cycles of graphs embedded on surfaces can be regarded as simple closed curves, we use the terminology above also for them.

An {\em orientation} $O$ of a graph $G$ is an assignment of one of the two directions to each edge of $G$, including each loop;
for an edge $e=uv$ with $u\neq v$, we obtain either $(u,v)$ or $(v,u)$, where $(u,v)$ denotes the edge directed from $u$ to $v$.
We denote by $G_O$ the directed graph obtained from $G$ by $O$, and for a subgraph $H$ of $G$, $H_O$ denotes $H$ with the directions given by $O$.
Orientations of graphs have been widely studied in the literature (see, e.g., \cite{R,T}).

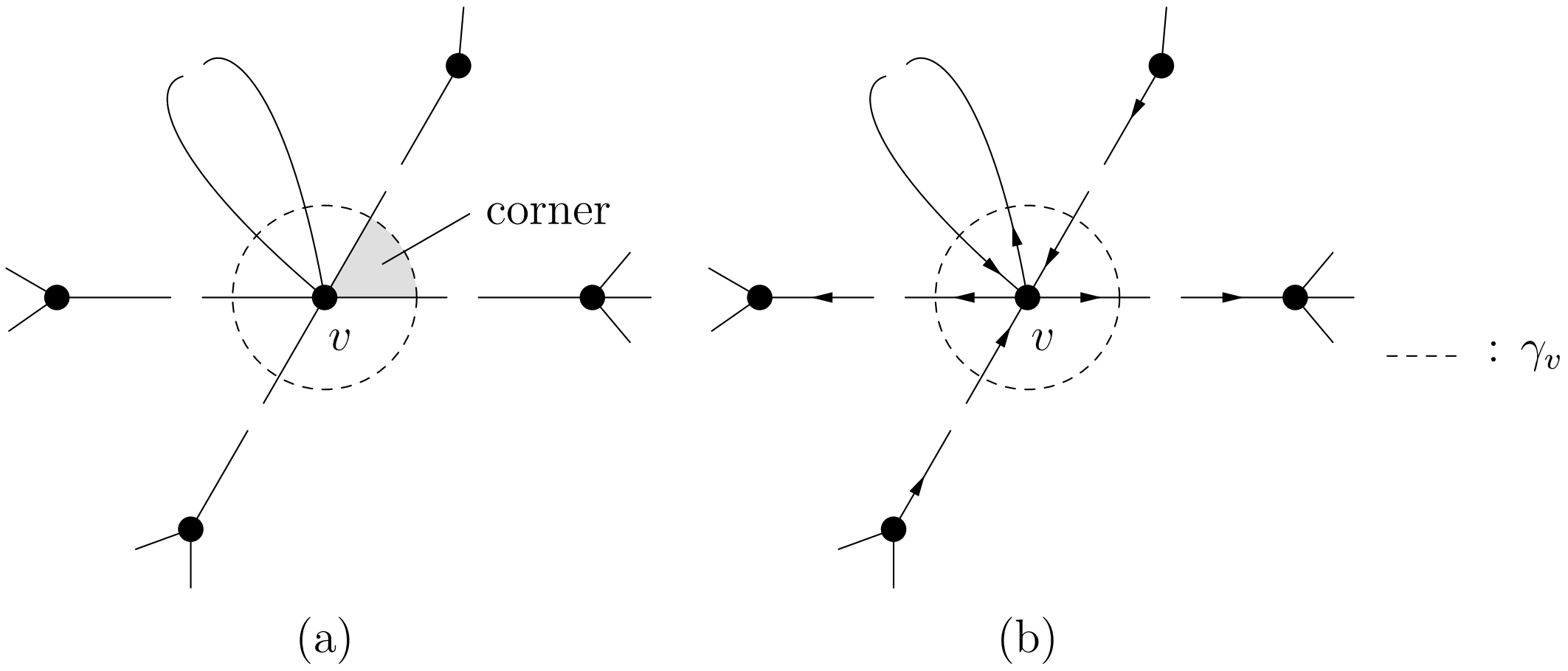
\begin{figure}[t]
\centering
\begin{tikzpicture}[scale=1.5,line cap=round,line join=round,
  edge/.style={line width=0.4pt},
  vtx/.style={circle,fill=black,inner sep=0pt,minimum size=6.5pt},
  arr/.style={postaction={decorate},decoration={markings,mark=at position #1 with {\arrow{Triangle[length=5.5pt,width=2.6pt]}}}},
  enc/.style={line width=0.4pt,dash pattern=on 2.5pt off 2.5pt},
  cut/.style={line width=0.4pt}]
\newcommand{\cutbar}[2]{\draw[cut] ($(#1)+(#2:0.08)$) -- ($(#1)+(#2:-0.08)$);}
% ---------- (a) ----------
\begin{scope}
\fill[gray!25] (0,0) -- (0:0.55) arc (0:60:0.55) -- cycle;
\foreach \a in {0,60,180,240} {
  \draw[edge] (0,0) -- (\a:0.73);
  \draw[edge] (\a:0.92) -- (\a:1.6);
  \node[vtx] at (\a:1.6) {};
}
\foreach \b in {-50,0,50} {\draw[edge] (0:1.6) -- ++(\b:0.35);}
\draw[edge] (60:1.6) -- ++(85:0.35);
\foreach \b in {150,215} {\draw[edge] (180:1.6) -- ++(\b:0.35);}
\foreach \b in {200,270} {\draw[edge] (240:1.6) -- ++(\b:0.35);}
\draw[edge,shorten >=3.2pt] (0,0) .. controls (100:1.25) and (110:1.65) .. (120:1.55);
\draw[edge,shorten <=3.2pt] (120:1.55) .. controls (130:1.65) and (140:1.25) .. (0,0);
\draw[enc] (0,0) circle (0.55);
\node[vtx] at (0,0) {};
\node at (-70:0.27) {$v$};
\node[anchor=west] at (30:1.0) {corner};
\draw[line width=0.4pt] (30:1.0) -- (30:0.4);
\node at (0,-2.05) {(a)};
\end{scope}
% ---------- (b) ----------
\begin{scope}[xshift=4.2cm]
\draw[edge,arr=19pt] (0,0) -- (0:0.73);
\draw[edge,arr=-8.5pt] (60:0.73) -- (0,0);
\draw[edge,arr=19pt] (0,0) -- (180:0.73);
\draw[edge,arr=-8.5pt] (240:0.73) -- (0,0);
\draw[edge,arr=0.55] (0:0.92) -- (0:1.6);
\draw[edge,arr=0.55] (60:1.6) -- (60:0.92);
\draw[edge,arr=0.55] (180:0.92) -- (180:1.6);
\draw[edge,arr=0.55] (240:1.6) -- (240:0.92);
\foreach \b in {-50,0,50} {\draw[edge] (0:1.6) -- ++(\b:0.35);}
\draw[edge] (60:1.6) -- ++(85:0.35);
\foreach \b in {150,215} {\draw[edge] (180:1.6) -- ++(\b:0.35);}
\foreach \b in {200,270} {\draw[edge] (240:1.6) -- ++(\b:0.35);}
\foreach \a in {0,60,180,240} {\node[vtx] at (\a:1.6) {};}
\draw[edge,arr=19pt,shorten >=3.2pt] (0,0) .. controls (100:1.25) and (110:1.65) .. (120:1.55);
\draw[edge,arr=-8.5pt,shorten <=3.2pt] (120:1.55) .. controls (130:1.65) and (140:1.25) .. (0,0);
\draw[enc] (0,0) circle (0.55);
\node[vtx] at (0,0) {};
\node at (-70:0.27) {$v$};
\node at (0,-2.05) {(b)};
\end{scope}
% ---------- legend ----------
\draw[enc] (6.35,-0.35) -- (6.8,-0.35); \node[anchor=west] at (6.85,-0.35) {: $\gamma_v$};
\end{tikzpicture}

\caption{(a) A vertex $v$ with an enclosed curve $\gamma_v$ and a corner at $v$ (shaded), where the gaps indicate the points at which the edges are cut into half-edges. (b) An orientation in which $v$ has the alternate property}
\label{fig:corner}
\end{figure}

Let $G$ be a graph, not necessarily Eulerian, embedded on a closed surface $F^2$.
Cutting each edge of $G$ at an interior point, we divide it into two halves, which are the {\em half-edges} of the edge; each half-edge contains exactly one end of the edge, and a half-edge containing a vertex $v$ is a half-edge {\em at} $v$.
In particular, a loop at $v$ is divided into two half-edges at $v$, and hence there are exactly $\deg_G(v)$ half-edges at $v$.
For a vertex $v$ of $G$, let $D_v$ be a closed disc on $F^2$ such that $v$ lies in the interior of $D_v$, no other vertex of $G$ lies in $D_v$, and the boundary $\gamma_v$ of $D_v$ meets $G$ at exactly $\deg_G(v)$ points, one on each half-edge at $v$;
the curve $\gamma_v$ is an {\em enclosed curve} of $v$, and the half-edges at $v$ have a cyclic order along $\gamma_v$.
Two half-edges at $v$ consecutive along $\gamma_v$ form a {\em corner} at $v$ (if $\deg_G(v)=1$, the unique half-edge at $v$ forms a corner with itself); each corner at $v$ lies in a face $f$ of $G$, and it is a corner of $f$ at $v$ (see Fig.~\ref{fig:corner}~(a)).

Let $G$ be a graph embedded on a closed surface $F^2$, and let $O$ be an orientation of $G$.
Let $e$ be an edge of $G$, and let $h$ and $h'$ be the two half-edges of $e$ such that, when we traverse $e$ along its direction in $G_O$, we first pass through $h$ and then through $h'$.
Then $h$ is {\em outgoing} and $h'$ is {\em incoming} in $G_O$, and these are the two {\em types} of half-edges.
Thus the two half-edges of each edge, including a loop, have different types, and the type of one of them determines the direction of the edge.
For a vertex $v$ of $G$, a corner at $v$ is {\em directed} in $G_O$ if its two half-edges have different types, and {\em undirected} otherwise.
A vertex $v\in V_e(G)$ has the {\em alternate property} in $G_O$ if incoming and outgoing half-edges at $v$ appear alternately along $\gamma_v$, i.e., every corner at $v$ is directed (see Fig.~\ref{fig:corner}~(b)), and $O$ is {\em good} if every even vertex of $G$ has the alternate property.

Let $W$ be a closed walk of $G$ traversing edges $e_1,\ldots,e_k$ in this order, where $k\geq 1$ and indices are taken modulo $k$.
For each $i$, let $h^-_i$ and $h^+_i$ be the half-edges of $e_i$ such that $W$ traverses $e_i$ from $h^-_i$ to $h^+_i$.
Then $h^+_i$ and $h^-_{i+1}$ are half-edges at the same vertex, and $W$ has a {\em sink} (resp., {\em source}) at $i$ in $G_O$ if both $h^+_i$ and $h^-_{i+1}$ are incoming (resp., outgoing) in $G_O$.
We regard a cycle $C$ of $G$ as a closed walk passing through each vertex of $C$ exactly once, where a loop is regarded as a cycle of length one.
A vertex $v$ of $C$ is a {\em sink} (resp., {\em source}) of $C$ in $G_O$ if $C$ has a sink (resp., source) at the index where $C$ passes through $v$, i.e., both half-edges of $C$ at $v$ are incoming (resp., outgoing) in $G_O$.
Note that a loop has neither sinks nor sources.
The following proposition is easy but fundamental.

\begin{pro}\label{pro:undirected}
Let $G$ be a graph embedded on a closed surface $F^2$, let $O$ be an orientation of $G$, and let $W$ be a closed walk of $G$.
Then the total number of sinks and sources of $W$ in $G_O$ is even.
Moreover, if this number is positive, then the sinks and the sources of $W$ appear alternately along $W$.
\end{pro}

When $G$ is an Eulerian graph embedded on a closed surface, an orientation of $G$ is good if and only if every vertex has the alternate property.
Good directed Eulerian graphs were discussed in \cite{ABM,ADHM,BCMP,BHS}; see also \cite{KS} for orientations of Eulerian plane graphs in which some specified vertices do not have the alternate property.
Nakamoto and Suzuki \cite{NS} gave the following characterization of Eulerian graphs on closed surfaces having good orientations.

\begin{thm}[Nakamoto and Suzuki \cite{NS}]\label{tm:good ori for Eule}
Let $G$ be an Eulerian graph embedded on a closed surface $F^2$, and let $G^*$ be the dual of $G$.
Then $G$ has a good orientation if and only if every $2$-sided (resp., $1$-sided) cycle of $G^*$ has even (resp., odd) length.
\end{thm}

Dunshee and Ellingham~\cite{DE} characterized embedded graphs whose edges can be oriented so that every face boundary is a directed walk, in terms of Petrie duality, and they pointed out that their characterization is equivalent to Theorem~\ref{tm:good ori for Eule} (see also \cite{Du}).

Moreover, Nakamoto and Suzuki \cite{NS} proposed a conjecture concerning general graphs, i.e., not necessarily Eulerian graphs, on closed surfaces having good orientations.
The necessity of the conjectured condition is easily verified, whereas the sufficiency is not.
In this paper, we prove the sufficiency, and thus obtain the following characterization.
For simplicity, the notation in the statement has been changed from that in \cite{NS};
the term ``even-flanked'' will be defined in Section~\ref{sec:proof}.

\begin{thm}\label{th:good ori}
Let $G$ be a graph, not necessarily Eulerian, embedded on a closed surface $F^2$. Then $G$ has a good orientation if and only if $G$ is even-flanked.
\end{thm}

This paper is organized as follows.
In Section~\ref{sec:proof}, we define even-flanked graphs, prove a lemma on edge contractions, and then prove Theorem~\ref{th:good ori}.
In Section~\ref{sec:better}, we discuss {\em better} orientations, which are good orientations with an additional condition on the odd vertices.
We characterize graphs on closed surfaces having better orientations (Theorem~\ref{th:better}), give an example of a graph that has a good orientation but no better orientation, and propose a problem on better orientations.

\section{Proof of Theorem~\ref{th:good ori}}\label{sec:proof}

Let $G$ be a graph embedded on a closed surface $F^2$, and let $C$ be a cycle of $G[V_e(G)]$.
For each $v \in V(C)$, we locally distinguish the left side and the right side of $C$ at $v$, and we define $\beta_C(v)=0$ (resp., $\beta_C(v)=1$) if an even (resp., odd) number of half-edges at $v$ cross the enclosed curve $\gamma_v$ on the left side;
note that the numbers of such half-edges on the left side and on the right side have the same parity, since $v$ is even.
Also, we define $\beta(C)=0$ (resp., $\beta(C)=1$) if $\sum_{v\in V(C)}\beta_C(v)$ is even (resp., odd).
The graph $G$ is {\em even-flanked} if $\beta(C)=0$ for every cycle $C$ of $G[V_e(G)]$.

For an edge $e=uv$ of $G$ with $u\neq v$, let $G/e$ denote the graph on $F^2$ obtained from $G$ by contracting $e$ into a new vertex $[uv]$; the edges parallel to $e$ become loops at $[uv]$, and $\deg_{G/e}([uv])=\deg_G(u)+\deg_G(v)-2$.

\begin{lm}\label{lm:even-flanked}
Let $G$ be a graph embedded on a closed surface $F^2$, and let $e=uv$ be an edge of $G$ joining two distinct even vertices $u$ and $v$.
Then the following hold.
\begin{itemize}
\item[(i)] If $G$ is even-flanked, then so is $G/e$.
\item[(ii)] If $G/e$ has a good orientation, then so does $G$.
\end{itemize}
\end{lm}

\begin{figure}[t]
\centering
% Fig.: the closed curve gamma_e and the contraction of e (TikZ)
\begin{tikzpicture}[scale=1.08,line cap=round,line join=round,
  edge/.style={line width=0.4pt},
  cyc/.style={line width=1.0pt},
  vtx/.style={circle,fill=black,inner sep=0pt,minimum size=6.5pt},
  enc/.style={line width=0.4pt,dash pattern=on 2.5pt off 2.5pt},
  gvtx/.style={circle,fill=black!30,draw=black,line width=0.4pt,inner sep=0pt,minimum size=6.5pt}]
\draw[edge] (1.672,0.000) -- (0.757,0.000);
\draw[edge] (0.643,0.000) -- (-0.272,0.000);
\path[postaction={decorate},decoration={markings,mark=at position 1 with {\arrow{Triangle[length=5.5pt,width=2.6pt]}}}] (1.190,0.000) -- (1.150,0.000);
\path[postaction={decorate},decoration={markings,mark=at position 1 with {\arrow{Triangle[length=5.5pt,width=2.6pt]}}}] (0.137,0.000) -- (0.097,0.000);
\node[above] at (0.700,0.016) {$e$};
\draw[edge] (-0.272,0.000) -- (-0.781,0.652);
\draw[edge] (-0.851,0.741) -- (-1.120,1.085);
\path[postaction={decorate},decoration={markings,mark=at position 1 with {\arrow{Triangle[length=5.5pt,width=2.6pt]}}}] (-0.689,0.533) -- (-0.663,0.501);
\path[postaction={decorate},decoration={markings,mark=at position 1 with {\arrow{Triangle[length=5.5pt,width=2.6pt]}}}] (-0.941,0.855) -- (-0.915,0.824);
\node[vtx] at (-1.120,1.085) {};
\draw[edge] (-0.272,0.000) -- (-0.527,-0.786);
\draw[edge] (-0.562,-0.894) -- (-0.698,-1.310);
\path[postaction={decorate},decoration={markings,mark=at position 1 with {\arrow{Triangle[length=5.5pt,width=2.6pt]}}}] (-0.503,-0.713) -- (-0.516,-0.751);
\path[postaction={decorate},decoration={markings,mark=at position 1 with {\arrow{Triangle[length=5.5pt,width=2.6pt]}}}] (-0.630,-1.102) -- (-0.642,-1.140);
\node[vtx] at (-0.698,-1.310) {};
\draw[edge] (1.672,0.000) -- (1.557,-0.818);
\draw[edge] (1.542,-0.931) -- (1.480,-1.363);
\path[postaction={decorate},decoration={markings,mark=at position 1 with {\arrow{Triangle[length=5.5pt,width=2.6pt]}}}] (1.578,-0.670) -- (1.584,-0.629);
\path[postaction={decorate},decoration={markings,mark=at position 1 with {\arrow{Triangle[length=5.5pt,width=2.6pt]}}}] (1.522,-1.075) -- (1.526,-1.034);
\node[vtx] at (1.480,-1.363) {};
\draw[edge] (1.672,0.000) -- (2.469,-0.214);
\draw[edge] (2.579,-0.243) -- (3.002,-0.356);
\path[postaction={decorate},decoration={markings,mark=at position 1 with {\arrow{Triangle[length=5.5pt,width=2.6pt]}}}] (2.396,-0.194) -- (2.435,-0.204);
\path[postaction={decorate},decoration={markings,mark=at position 1 with {\arrow{Triangle[length=5.5pt,width=2.6pt]}}}] (2.791,-0.300) -- (2.830,-0.310);
\node[vtx] at (3.002,-0.356) {};
\draw[edge] (-1.120,1.085) -- (-1.162,1.325);
\draw[edge] (-1.120,1.085) -- (-1.354,1.147);
\draw[edge] (-0.698,-1.310) -- (-0.897,-1.449);
\draw[edge] (1.480,-1.363) -- (1.325,-1.550);
\draw[edge] (1.480,-1.363) -- (1.602,-1.574);
\draw[edge] (3.002,-0.356) -- (3.231,-0.273);
\draw[edge] (3.002,-0.356) -- (3.174,-0.528);
\draw[edge] (3.002,-0.356) -- (3.242,-0.399);
\draw[edge] (-0.272,0.000) .. controls (-0.051,0.608) and (0.288,0.931) .. (0.633,0.968);
\draw[edge] (0.767,0.968) .. controls (1.112,0.931) and (1.451,0.608) .. (1.672,0.000);
\path[postaction={decorate},decoration={markings,mark=at position 1 with {\arrow{Triangle[length=5.5pt,width=2.6pt]}}}] (0.330,0.859) -- (0.394,0.895);
\path[postaction={decorate},decoration={markings,mark=at position 1 with {\arrow{Triangle[length=5.5pt,width=2.6pt]}}}] (1.006,0.895) -- (1.070,0.859);
\draw[edge] (-0.272,0.000) .. controls (-1.113,0.210) and (-1.614,0.395) .. (-1.560,-0.144);
\draw[edge] (-1.531,-0.305) .. controls (-1.398,-0.831) and (-0.990,-0.484) .. (-0.272,0.000);
\path[postaction={decorate},decoration={markings,mark=at position 1 with {\arrow{Triangle[length=5.5pt,width=2.6pt]}}}] (-1.431,0.183) -- (-1.458,0.169);
\path[postaction={decorate},decoration={markings,mark=at position 1 with {\arrow{Triangle[length=5.5pt,width=2.6pt]}}}] (-1.278,-0.568) -- (-1.245,-0.565);
\draw[enc] (0.700,0.000) ellipse (1.579 and 0.583);
\node[vtx] at (-0.272,0.000) {};
\node[vtx] at (1.672,0.000) {};
\node at (-0.055,-0.169) {$u$};
\node at (1.455,-0.169) {$v$};
\node at (-1.730,1.215) {$G$};
\draw[line width=0.4pt,-{Triangle[length=5.5pt,width=2.6pt]}] (4.55,0.15) -- (5.85,0.15);
\node[above] at (5.2,0.17) {contraction of $e$};
\node[gvtx] at (4.85,-0.4) {}; \node[anchor=west] at (4.95,-0.4) {: $[uv]$};
\draw[enc] (4.65,-0.9) -- (5.05,-0.9); \node[anchor=west] at (5.1,-0.9) {: $\gamma_e$};
\draw[edge] (8.750,0.000) -- (8.242,0.652);
\draw[edge] (8.171,0.741) -- (7.902,1.085);
\path[postaction={decorate},decoration={markings,mark=at position 1 with {\arrow{Triangle[length=5.5pt,width=2.6pt]}}}] (8.378,0.475) -- (8.404,0.444);
\path[postaction={decorate},decoration={markings,mark=at position 1 with {\arrow{Triangle[length=5.5pt,width=2.6pt]}}}] (8.082,0.855) -- (8.107,0.824);
\node[vtx] at (7.902,1.085) {};
\draw[edge] (8.750,0.000) -- (8.494,-0.786);
\draw[edge] (8.460,-0.894) -- (8.324,-1.310);
\path[postaction={decorate},decoration={markings,mark=at position 1 with {\arrow{Triangle[length=5.5pt,width=2.6pt]}}}] (8.541,-0.643) -- (8.529,-0.682);
\path[postaction={decorate},decoration={markings,mark=at position 1 with {\arrow{Triangle[length=5.5pt,width=2.6pt]}}}] (8.392,-1.102) -- (8.380,-1.140);
\node[vtx] at (8.324,-1.310) {};
\draw[edge] (8.750,0.000) -- (9.033,-0.776);
\draw[edge] (9.071,-0.883) -- (9.221,-1.293);
\path[postaction={decorate},decoration={markings,mark=at position 1 with {\arrow{Triangle[length=5.5pt,width=2.6pt]}}}] (8.957,-0.567) -- (8.943,-0.529);
\path[postaction={decorate},decoration={markings,mark=at position 1 with {\arrow{Triangle[length=5.5pt,width=2.6pt]}}}] (9.121,-1.020) -- (9.107,-0.982);
\node[vtx] at (9.221,-1.293) {};
\draw[edge] (8.750,0.000) -- (9.526,-0.283);
\draw[edge] (9.633,-0.321) -- (10.043,-0.471);
\path[postaction={decorate},decoration={markings,mark=at position 1 with {\arrow{Triangle[length=5.5pt,width=2.6pt]}}}] (9.386,-0.231) -- (9.424,-0.246);
\path[postaction={decorate},decoration={markings,mark=at position 1 with {\arrow{Triangle[length=5.5pt,width=2.6pt]}}}] (9.839,-0.396) -- (9.877,-0.410);
\node[vtx] at (10.043,-0.471) {};
\draw[edge] (7.902,1.085) -- (7.860,1.325);
\draw[edge] (7.902,1.085) -- (7.668,1.147);
\draw[edge] (8.324,-1.310) -- (8.125,-1.449);
\draw[edge] (9.221,-1.293) -- (9.170,-1.532);
\draw[edge] (9.221,-1.293) -- (9.412,-1.444);
\draw[edge] (10.043,-0.471) -- (10.278,-0.409);
\draw[edge] (10.043,-0.471) -- (10.200,-0.657);
\draw[edge] (10.043,-0.471) -- (10.278,-0.534);
\draw[edge] (8.750,0.000) .. controls (7.909,0.210) and (7.408,0.395) .. (7.462,-0.144);
\draw[edge] (7.491,-0.305) .. controls (7.624,-0.831) and (8.032,-0.484) .. (8.750,0.000);
\path[postaction={decorate},decoration={markings,mark=at position 1 with {\arrow{Triangle[length=5.5pt,width=2.6pt]}}}] (7.591,0.183) -- (7.564,0.169);
\path[postaction={decorate},decoration={markings,mark=at position 1 with {\arrow{Triangle[length=5.5pt,width=2.6pt]}}}] (7.744,-0.568) -- (7.777,-0.565);
\draw[edge] (8.750,0.000) .. controls (9.531,0.488) and (10.042,0.733) .. (9.591,1.090);
\draw[edge] (9.446,1.187) .. controls (8.946,1.474) and (8.909,0.906) .. (8.750,0.000);
\path[postaction={decorate},decoration={markings,mark=at position 1 with {\arrow{Triangle[length=5.5pt,width=2.6pt]}}}] (9.736,0.731) -- (9.719,0.700);
\path[postaction={decorate},decoration={markings,mark=at position 1 with {\arrow{Triangle[length=5.5pt,width=2.6pt]}}}] (9.074,1.203) -- (9.098,1.224);
\draw[enc] (8.750,0.000) circle (0.405);
\node[gvtx] at (8.750,0.000) {};
\node[font=\scriptsize] at (8.703,0.667) {$y_{1}$};
\node[font=\scriptsize] at (8.223,0.410) {$y_{2}$};
\node[font=\scriptsize] at (8.082,-0.001) {$y_{3}$};
\node[font=\scriptsize] at (8.304,-0.497) {$y_{4}$};
\node[font=\scriptsize] at (8.704,-0.667) {$y_{5}$};
\node[font=\scriptsize] at (9.124,-0.553) {$y_{6}$};
\node[font=\scriptsize] at (9.414,-0.069) {$y_{7}$};
\node[font=\scriptsize] at (9.213,0.482) {$y_{8}$};
\node at (7.413,1.215) {$G'$};
\end{tikzpicture}
\caption{The closed curve $\gamma_e$ in $G$ and the half-edges $y_1,\ldots,y_s$ at $[uv]$ in $G'$ in the proof of Lemma~\ref{lm:even-flanked}~(ii)}
\label{enclosed}
\end{figure}
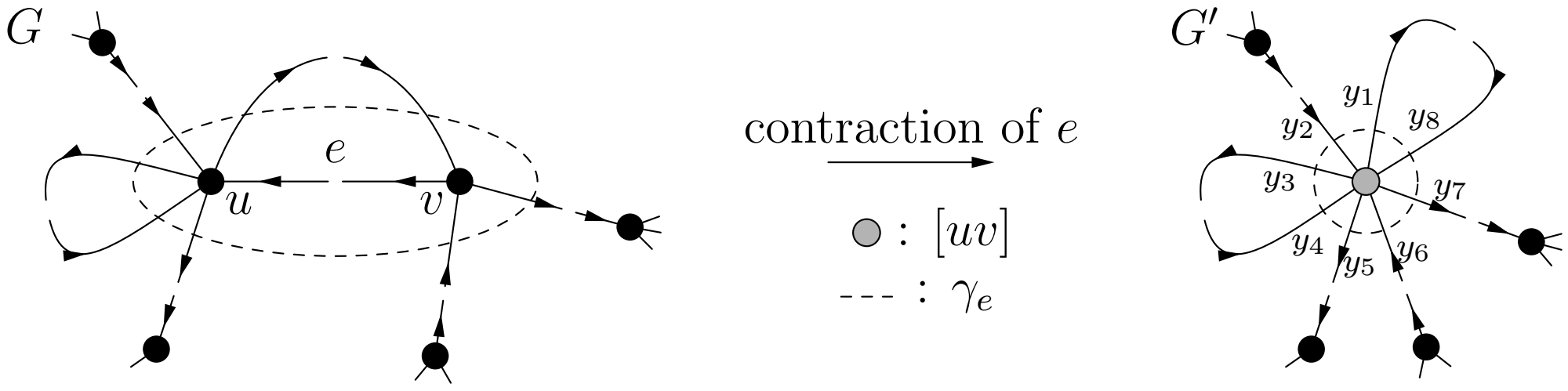

\begin{Proof}
Let $G'=G/e$, $\deg_G(u)=a$ and $\deg_G(v)=b$.
Since $a$ and $b$ are even, $[uv]$ is an even vertex of $G'$ with $\deg_{G'}([uv])=a+b-2$, and the parity of the degree of every other vertex is unchanged.
Hence $G'[V_e(G')]=G[V_e(G)]/e$.

We first fix notation on the half-edges of $G$ at $u$ and $v$ and those of $G'$ at $[uv]$.
Let $h^u_0$ and $h^v_0$ be the half-edges of $e$ at $u$ and at $v$, respectively.
Let $D_e$ be a closed disc on $F^2$ such that $e$ lies in the interior of $D_e$, no vertex of $G$ other than $u$ and $v$ lies in $D_e$, and the boundary $\gamma_e$ of $D_e$ meets $G$ at exactly $a+b-2$ points, one on each half-edge of $G$ at $u$ or $v$ other than $h^u_0$ and $h^v_0$.
Traversing $\gamma_e$ in one direction, we meet the $a-1$ half-edges of $G$ at $u$ other than $h^u_0$ consecutively and then the $b-1$ half-edges of $G$ at $v$ other than $h^v_0$; let $h^u_1,\ldots,h^u_{a-1}$ and $h^v_1,\ldots,h^v_{b-1}$ be these half-edges in this order.
Then the half-edges of $G$ at $u$ (resp., $v$) are $h^u_0,h^u_1,\ldots,h^u_{a-1}$ (resp., $h^v_0,h^v_1,\ldots,h^v_{b-1}$) in this cyclic order along $\gamma_u$ (resp., $\gamma_v$).
For each edge $g\neq e$ of $G$ incident to $x\in\{u,v\}$, the half-edge of $g$ at $x$ naturally corresponds to a half-edge of $G'$ at $[uv]$.
In particular, for an edge $g\neq e$ joining $u$ and $v$, the half-edges of $g$ at $u$ and at $v$ correspond to the two half-edges of the loop $g$ of $G'$ at $[uv]$.
By this natural correspondence, we use the same symbols $h^u_1,\ldots,h^u_{a-1},h^v_1,\ldots,h^v_{b-1}$ also for the half-edges of $G'$ at $[uv]$.
Since $\gamma_e$ is an enclosed curve of $[uv]$ in $G'$, the half-edges of $G'$ at $[uv]$ are $h^u_1,\ldots,h^u_{a-1},h^v_1,\ldots,h^v_{b-1}$ in this cyclic order along $\gamma_e$.

(i) Suppose that $G$ is even-flanked, and let $C'$ be a cycle of $G'[V_e(G')]$.
If $C'$ does not pass through $[uv]$, then $C'$ is a cycle of $G[V_e(G)]$, and hence $\beta(C')=0$.
Suppose that $C'$ passes through $[uv]$.
By the symmetry of $u$ and $v$, we may assume that the two half-edges of $C'$ at $[uv]$ are either $h^u_i$ and $h^u_j$ for some $1\leq i<j\leq a-1$, or $h^u_i$ and $h^v_k$ for some $1\leq i\leq a-1$ and $1\leq k\leq b-1$.
In the former case, $C'$ corresponds to the cycle $C$ of $G[V_e(G)]$ whose half-edges at $u$ are $h^u_i$ and $h^u_j$.
Since the half-edges between them on one side are $h^u_{i+1},\ldots,h^u_{j-1}$ both along $\gamma_u$ and along $\gamma_e$, we have $\beta(C')=\beta(C)=0$.
In the latter case, $C'$ corresponds to the cycle $C$ of $G[V_e(G)]$ containing $e$ whose half-edges are $h^u_0$ and $h^u_i$ at $u$ and $h^v_0$ and $h^v_k$ at $v$.
Counting the half-edges between them on one side, we have $\beta_C(u)\equiv i-1$, $\beta_C(v)\equiv k-1$ and $\beta_{C'}([uv])\equiv (a-1-i)+(k-1)\equiv (i-1)+(k-1) \pmod 2$, since $a$ is even.
Hence $\beta(C')=\beta(C)=0$, and $G'$ is even-flanked.

(ii) Suppose that $G'$ has a good orientation $O'$.
Let $s=a+b-2$, and let $y_1,\ldots,y_s$ denote $h^u_1,\ldots,h^u_{a-1},h^v_1,\ldots,h^v_{b-1}$ in this order (see Fig.~\ref{enclosed}).
Since $[uv]$ is an even vertex of $G'$ and reversing all edges preserves goodness, we may assume that $y_i$ is outgoing in $G'_{O'}$ if $i$ is odd and incoming if $i$ is even.

We define an orientation $O$ of $G$ as follows.
Note that $G-\{u,v\}=G'-[uv]$.
Each edge of $G$ not incident to $u$ or $v$ has the same direction as in $O'$.
Each edge of $G$ incident to $u$ or $v$, other than $e$, is directed so that each of its half-edges at $u$ or $v$ has the same type as the corresponding half-edge at $[uv]$ in $G'_{O'}$.
This is well defined: for an edge $g\neq e$ of $G$ joining $u$ and $v$, and for a loop $g$ of $G$ at $u$ or $v$, the two half-edges of $g$ correspond to the two half-edges of the loop $g$ of $G'$ at $[uv]$, which have different types in $G'_{O'}$.
Finally, $e$ is directed from $v$ to $u$.

Every even vertex of $G$ other than $u$ and $v$ has the same half-edges with the same types as in $G'_{O'}$, and hence has the alternate property.
Along $\gamma_u$, the half-edges $h^u_1,\ldots,h^u_{a-1}$ (i.e., $y_1,\ldots,y_{a-1}$) are alternately outgoing and incoming, starting and ending with outgoing ones since $a-1$ is odd, and $h^u_0$ is incoming.
Along $\gamma_v$, the half-edges $h^v_1,\ldots,h^v_{b-1}$ (i.e., $y_a,\ldots,y_s$) start and end with incoming ones since $a$ and $s$ are even, and $h^v_0$ is outgoing.
Hence $u$ and $v$ also have the alternate property, and $O$ is a good orientation of $G$.
\end{Proof}

\begin{Proofof}{Theorem \ref{th:good ori}}
We first show the necessity.
Let $O$ be a good orientation of $G$.
If $G[V_e(G)]$ has no cycles, then $G$ is even-flanked by definition.
Let $C$ be a cycle of $G[V_e(G)]$.
We show that $\beta(C)=0$.
Let $v\in V(C)$.
Since $v$ has the alternate property in $G_O$, $v$ is neither a sink nor a source of $C$, i.e., the two half-edges of $C$ at $v$ have different types, if and only if an even number of half-edges at $v$ lie between them on one side, i.e., $\beta_C(v)=0$ (see Fig.~\ref{even-flanked}).
Hence the total number of sinks and sources of $C$ is congruent to $\sum_{v\in V(C)}\beta_C(v)$ modulo $2$, and it is even by Proposition~\ref{pro:undirected}.
Therefore, $\beta(C)=0$.

\begin{figure}[t]
\centering
% Fig.: an even vertex v on a cycle C (TikZ)
\begin{tikzpicture}[line cap=round,line join=round,
  edge/.style={line width=0.4pt},
  cyc/.style={line width=1.0pt},
  vtx/.style={circle,fill=black,inner sep=0pt,minimum size=6.5pt},
  enc/.style={line width=0.4pt,dash pattern=on 2.5pt off 2.5pt}]
\draw[cyc] (0.000,0.000) -- (0.673,0.181);
\draw[cyc] (0.788,0.211) -- (1.224,0.328);
\path[postaction={decorate},decoration={markings,mark=at position 1 with {\arrow{Triangle[length=5.5pt,width=2.6pt]}}}] (0.544,0.146) -- (0.581,0.156);
\path[postaction={decorate},decoration={markings,mark=at position 1 with {\arrow{Triangle[length=5.5pt,width=2.6pt]}}}] (1.006,0.269) -- (1.044,0.280);
\node[vtx] at (1.224,0.328) {};
\draw[edge] (0.000,0.000) -- (0.348,0.604);
\draw[edge] (0.408,0.707) -- (0.634,1.098);
\path[postaction={decorate},decoration={markings,mark=at position 1 with {\arrow{Triangle[length=5.5pt,width=2.6pt]}}}] (0.246,0.426) -- (0.226,0.392);
\path[postaction={decorate},decoration={markings,mark=at position 1 with {\arrow{Triangle[length=5.5pt,width=2.6pt]}}}] (0.485,0.841) -- (0.465,0.806);
\node[vtx] at (0.634,1.098) {};
\draw[edge] (0.000,0.000) -- (-0.348,0.604);
\draw[edge] (-0.408,0.707) -- (-0.634,1.098);
\path[postaction={decorate},decoration={markings,mark=at position 1 with {\arrow{Triangle[length=5.5pt,width=2.6pt]}}}] (-0.281,0.487) -- (-0.301,0.521);
\path[postaction={decorate},decoration={markings,mark=at position 1 with {\arrow{Triangle[length=5.5pt,width=2.6pt]}}}] (-0.520,0.902) -- (-0.540,0.936);
\node[vtx] at (-0.634,1.098) {};
\draw[cyc] (0.000,0.000) -- (-0.673,0.181);
\draw[cyc] (-0.788,0.211) -- (-1.224,0.328);
\path[postaction={decorate},decoration={markings,mark=at position 1 with {\arrow{Triangle[length=5.5pt,width=2.6pt]}}}] (-0.474,0.127) -- (-0.436,0.117);
\path[postaction={decorate},decoration={markings,mark=at position 1 with {\arrow{Triangle[length=5.5pt,width=2.6pt]}}}] (-0.937,0.251) -- (-0.899,0.241);
\node[vtx] at (-1.224,0.328) {};
\draw[edge] (0.000,0.000) -- (-0.239,-0.655);
\draw[edge] (-0.279,-0.767) -- (-0.433,-1.192);
\path[postaction={decorate},decoration={markings,mark=at position 1 with {\arrow{Triangle[length=5.5pt,width=2.6pt]}}}] (-0.193,-0.528) -- (-0.206,-0.565);
\path[postaction={decorate},decoration={markings,mark=at position 1 with {\arrow{Triangle[length=5.5pt,width=2.6pt]}}}] (-0.356,-0.979) -- (-0.370,-1.016);
\node[vtx] at (-0.433,-1.192) {};
\draw[edge] (0.000,0.000) -- (0.239,-0.655);
\draw[edge] (0.279,-0.767) -- (0.433,-1.192);
\path[postaction={decorate},decoration={markings,mark=at position 1 with {\arrow{Triangle[length=5.5pt,width=2.6pt]}}}] (0.168,-0.462) -- (0.155,-0.425);
\path[postaction={decorate},decoration={markings,mark=at position 1 with {\arrow{Triangle[length=5.5pt,width=2.6pt]}}}] (0.332,-0.912) -- (0.319,-0.875);
\node[vtx] at (0.433,-1.192) {};
\draw[cyc,dotted] (-1.224,0.328) -- (-1.568,0.236);
\draw[cyc,dotted] (1.224,0.328) -- (1.568,0.236);
\draw[edge] (0.634,1.098) -- (0.855,1.117);
\draw[edge] (0.634,1.098) -- (0.558,1.306);
\draw[edge] (-0.634,1.098) -- (-0.848,1.155);
\draw[edge] (-0.433,-1.192) -- (-0.642,-1.266);
\draw[edge] (0.433,-1.192) -- (0.625,-1.302);
\draw[edge] (0.433,-1.192) -- (0.357,-1.399);
\draw[enc] (0.000,0.000) circle (0.356);
\node[vtx] at (0.000,0.000) {};
\node at (-1.268,0.078) {$u$};
\node at (1.268,0.078) {$w$};
\node at (-1.390,0.617) {$C$};
\draw[edge] (1.183,1.225) arc (46:134:1.703);
\node[above] at (0.000,1.703) {even};
\node at (0.000,-1.850) {(a) neither sink nor source};
\node at (-0.496,-0.211) {$v$};
\draw[cyc] (4.700,0.000) -- (5.373,0.181);
\draw[cyc] (5.488,0.211) -- (5.924,0.328);
\path[postaction={decorate},decoration={markings,mark=at position 1 with {\arrow{Triangle[length=5.5pt,width=2.6pt]}}}] (5.174,0.127) -- (5.137,0.117);
\path[postaction={decorate},decoration={markings,mark=at position 1 with {\arrow{Triangle[length=5.5pt,width=2.6pt]}}}] (5.637,0.251) -- (5.599,0.241);
\node[vtx] at (5.924,0.328) {};
\draw[edge] (4.700,0.000) -- (4.700,0.697);
\draw[edge] (4.700,0.815) -- (4.700,1.267);
\path[postaction={decorate},decoration={markings,mark=at position 1 with {\arrow{Triangle[length=5.5pt,width=2.6pt]}}}] (4.700,0.562) -- (4.700,0.602);
\path[postaction={decorate},decoration={markings,mark=at position 1 with {\arrow{Triangle[length=5.5pt,width=2.6pt]}}}] (4.700,1.041) -- (4.700,1.081);
\node[vtx] at (4.700,1.267) {};
\draw[cyc] (4.700,0.000) -- (4.027,0.181);
\draw[cyc] (3.912,0.211) -- (3.476,0.328);
\path[postaction={decorate},decoration={markings,mark=at position 1 with {\arrow{Triangle[length=5.5pt,width=2.6pt]}}}] (4.226,0.127) -- (4.263,0.117);
\path[postaction={decorate},decoration={markings,mark=at position 1 with {\arrow{Triangle[length=5.5pt,width=2.6pt]}}}] (3.763,0.251) -- (3.801,0.241);
\node[vtx] at (3.476,0.328) {};
\draw[edge] (4.700,0.000) -- (4.700,-0.697);
\draw[edge] (4.700,-0.815) -- (4.700,-1.267);
\path[postaction={decorate},decoration={markings,mark=at position 1 with {\arrow{Triangle[length=5.5pt,width=2.6pt]}}}] (4.700,-0.562) -- (4.700,-0.602);
\path[postaction={decorate},decoration={markings,mark=at position 1 with {\arrow{Triangle[length=5.5pt,width=2.6pt]}}}] (4.700,-1.041) -- (4.700,-1.081);
\node[vtx] at (4.700,-1.267) {};
\draw[cyc,dotted] (3.476,0.328) -- (3.132,0.236);
\draw[cyc,dotted] (5.924,0.328) -- (6.268,0.236);
\draw[edge] (4.700,1.267) -- (4.882,1.395);
\draw[edge] (4.700,1.267) -- (4.531,1.409);
\draw[edge] (4.700,-1.267) -- (4.857,-1.424);
\draw[enc] (4.700,0.000) circle (0.356);
\node[vtx] at (4.700,0.000) {};
\node at (3.432,0.078) {$u$};
\node at (5.968,0.078) {$w$};
\node at (3.310,0.617) {$C$};
\draw[edge] (5.112,1.652) arc (76:104:1.703);
\node[above] at (4.700,1.703) {odd};
\node at (4.700,-1.850) {(b) sink};
\node at (4.204,-0.211) {$v$};
\draw[cyc] (9.400,0.000) -- (10.073,0.181);
\draw[cyc] (10.188,0.211) -- (10.624,0.328);
\path[postaction={decorate},decoration={markings,mark=at position 1 with {\arrow{Triangle[length=5.5pt,width=2.6pt]}}}] (9.944,0.146) -- (9.981,0.156);
\path[postaction={decorate},decoration={markings,mark=at position 1 with {\arrow{Triangle[length=5.5pt,width=2.6pt]}}}] (10.406,0.269) -- (10.444,0.280);
\node[vtx] at (10.624,0.328) {};
\draw[edge] (9.400,0.000) -- (9.800,0.571);
\draw[edge] (9.868,0.669) -- (10.127,1.039);
\path[postaction={decorate},decoration={markings,mark=at position 1 with {\arrow{Triangle[length=5.5pt,width=2.6pt]}}}] (9.682,0.402) -- (9.659,0.370);
\path[postaction={decorate},decoration={markings,mark=at position 1 with {\arrow{Triangle[length=5.5pt,width=2.6pt]}}}] (9.957,0.795) -- (9.934,0.762);
\node[vtx] at (10.127,1.039) {};
\draw[edge] (9.400,0.000) -- (9.400,0.697);
\draw[edge] (9.400,0.815) -- (9.400,1.267);
\path[postaction={decorate},decoration={markings,mark=at position 1 with {\arrow{Triangle[length=5.5pt,width=2.6pt]}}}] (9.400,0.562) -- (9.400,0.602);
\path[postaction={decorate},decoration={markings,mark=at position 1 with {\arrow{Triangle[length=5.5pt,width=2.6pt]}}}] (9.400,1.041) -- (9.400,1.081);
\node[vtx] at (9.400,1.267) {};
\draw[edge] (9.400,0.000) -- (9.000,0.571);
\draw[edge] (8.932,0.669) -- (8.673,1.039);
\path[postaction={decorate},decoration={markings,mark=at position 1 with {\arrow{Triangle[length=5.5pt,width=2.6pt]}}}] (9.118,0.402) -- (9.141,0.370);
\path[postaction={decorate},decoration={markings,mark=at position 1 with {\arrow{Triangle[length=5.5pt,width=2.6pt]}}}] (8.843,0.795) -- (8.866,0.762);
\node[vtx] at (8.673,1.039) {};
\draw[cyc] (9.400,0.000) -- (8.727,0.181);
\draw[cyc] (8.612,0.211) -- (8.176,0.328);
\path[postaction={decorate},decoration={markings,mark=at position 1 with {\arrow{Triangle[length=5.5pt,width=2.6pt]}}}] (8.856,0.146) -- (8.819,0.156);
\path[postaction={decorate},decoration={markings,mark=at position 1 with {\arrow{Triangle[length=5.5pt,width=2.6pt]}}}] (8.394,0.269) -- (8.356,0.280);
\node[vtx] at (8.176,0.328) {};
\draw[edge] (9.400,0.000) -- (9.400,-0.697);
\draw[edge] (9.400,-0.815) -- (9.400,-1.267);
\path[postaction={decorate},decoration={markings,mark=at position 1 with {\arrow{Triangle[length=5.5pt,width=2.6pt]}}}] (9.400,-0.491) -- (9.400,-0.452);
\path[postaction={decorate},decoration={markings,mark=at position 1 with {\arrow{Triangle[length=5.5pt,width=2.6pt]}}}] (9.400,-0.970) -- (9.400,-0.931);
\node[vtx] at (9.400,-1.267) {};
\draw[cyc,dotted] (8.176,0.328) -- (7.832,0.236);
\draw[cyc,dotted] (10.624,0.328) -- (10.968,0.236);
\draw[edge] (10.127,1.039) -- (10.349,1.039);
\draw[edge] (10.127,1.039) -- (10.070,1.252);
\draw[edge] (9.400,1.267) -- (9.243,1.424);
\draw[edge] (8.673,1.039) -- (8.730,1.252);
\draw[edge] (9.400,-1.267) -- (9.542,-1.436);
\draw[edge] (9.400,-1.267) -- (9.258,-1.436);
\draw[enc] (9.400,0.000) circle (0.356);
\node[vtx] at (9.400,0.000) {};
\node at (8.132,0.078) {$u$};
\node at (10.668,0.078) {$w$};
\node at (8.010,0.617) {$C$};
\draw[edge] (10.685,1.118) arc (41:139:1.703);
\node[above] at (9.400,1.703) {odd};
\node at (9.400,-1.850) {(c) source};
\node at (8.904,-0.211) {$v$};
\draw[enc] (9.8,-2.35) -- (10.25,-2.35); \node[anchor=west] at (10.3,-2.35) {: $\gamma_v$};
\end{tikzpicture}
\caption{An even vertex $v$ with the alternate property on a cycle $C$ passing through $u$, $v$ and $w$: $v$ is neither a sink nor a source of $C$ in (a), a sink of $C$ in (b), and a source of $C$ in (c)}
\label{even-flanked}
\end{figure}
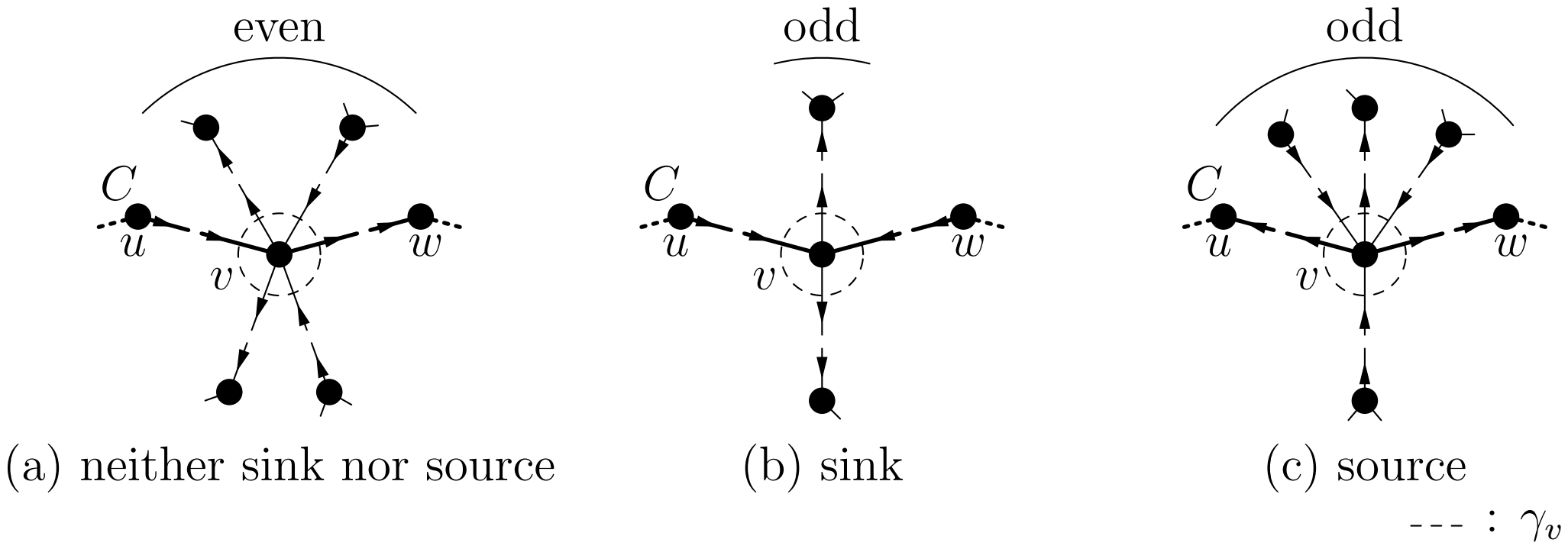

\medskip
Next, we show the sufficiency.
For a graph $G$ on $F^2$, let $\varepsilon(G)$ be the number of edges of $G[V_e(G)]$ that are not loops.
We show that every even-flanked graph $G$ on $F^2$ has a good orientation by induction on $\varepsilon(G)$.

Suppose that $\varepsilon(G)=0$.
For each even vertex $w$ of $G$ with $\deg_G(w)=d$, let $h_1,\ldots,h_d$ be the half-edges at $w$ in this order along $\gamma_w$; we direct the edges of $G$ so that $h_i$ is incoming if $i$ is odd and outgoing if $i$ is even.
Since $\varepsilon(G)=0$, every edge incident to $w$ other than the loops at $w$ joins $w$ to an odd vertex, and hence this rule imposes a condition on exactly one of its half-edges.
For a loop $\ell$ at $w$, let $h_p$ and $h_q$ be the two half-edges of $\ell$.
Since $\ell$ is a cycle of $G[V_e(G)]$ and $G$ is even-flanked, we have $|p-q|-1\equiv\beta_\ell(w)=\beta(\ell)=0 \pmod 2$, and hence $h_p$ and $h_q$ have different types.
Therefore, this rule gives a direction of $\ell$.
We direct the remaining edges, i.e., the edges joining odd vertices, arbitrarily.
Then every even vertex of $G$ has the alternate property, and hence the resulting orientation of $G$ is good.

Suppose that $\varepsilon(G)\geq 1$, and let $e=uv$ be an edge of $G[V_e(G)]$ with $u\neq v$.
By Lemma~\ref{lm:even-flanked}~(i), $G/e$ is even-flanked.
Moreover, $\varepsilon(G/e)<\varepsilon(G)$, since $e$ disappears and the edges parallel to $e$ become loops.
By the induction hypothesis, $G/e$ has a good orientation, and hence so does $G$ by Lemma~\ref{lm:even-flanked}~(ii).
\end{Proofof}

Combining Theorems~\ref{tm:good ori for Eule} and \ref{th:good ori}, we obtain the following.

\begin{cor}\label{cor:eulerian}
Let $G$ be an Eulerian graph embedded on a closed surface $F^2$, and let $G^*$ be the dual of $G$.
Then $G$ is even-flanked if and only if every $2$-sided (resp., $1$-sided) cycle of $G^*$ has even (resp., odd) length.
\end{cor}

\section{Better orientations}\label{sec:better}

Let $G$ be a graph embedded on a closed surface $F^2$, and let $O$ be an orientation of $G$.
For a vertex $v$ of degree $d$ of $G$, the types of the half-edges at $v$ change an even number of times along $\gamma_v$; hence the number of directed corners at $v$ is even, and the number of undirected corners at $v$ is congruent to $d$ modulo $2$.
In particular, every odd vertex has at least one undirected corner.
A vertex $v \in V_o(G)$ has the {\em semi-alternate property} in $G_O$ if there exists exactly one undirected corner at $v$.
(If $\deg(v)=1$, then the unique corner at $v$ is undirected, and hence $v$ always has the semi-alternate property.)
An orientation $O$ of $G$ is {\em better} if each vertex of $V_e(G)$ has the alternate property and each vertex of $V_o(G)$ has the semi-alternate property.
Clearly, every better orientation is a good orientation.

We introduce an auxiliary Eulerian graph obtained from $G$ by adding new edges in its faces.
An {\em odd matching} of $G$ is a set $M$ of new edges, which are not edges of $G$, added to $G$ on $F^2$ so that the following conditions hold:
\begin{itemize}
\item[(M1)] each edge of $M$ is drawn in the interior of a face $f$ of $G$ and joins two vertices $x$ and $y$ of $G$ on the boundary of $f$, entering $x$ through a corner of $f$ at $x$ and $y$ through a corner of $f$ at $y$;
\item[(M2)] no two edges of $M$ cross each other; and
\item[(M3)] each odd vertex of $G$ is incident to exactly one edge of $M$, and no even vertex of $G$ is incident to an edge of $M$.
\end{itemize}
Note that $M$ is not a set of edges of $G$ but a set of edges added to $G$; by (M3), each edge of $M$ joins two distinct odd vertices of $G$.
For an odd matching $M$ of $G$, we denote by $G\cup M$ the graph on $F^2$ obtained from $G$ by adding all edges of $M$, i.e., $V(G\cup M)=V(G)$ and $E(G\cup M)=E(G)\cup M$.
Then $G\cup M$ is an Eulerian graph $2$-cell embedded on $F^2$, since each edge of $M$ divides a $2$-cell face into two $2$-cell faces.
Note that $V_o(G)=\emptyset$ if and only if $M=\emptyset$ is an odd matching of $G$, and in this case $G\cup M=G$.

Using Theorem~\ref{tm:good ori for Eule} for the Eulerian graph $G\cup M$, we obtain the following characterization of graphs having better orientations.

\begin{thm}\label{th:better}
Let $G$ be a graph embedded on a closed surface $F^2$.
Then $G$ has a better orientation if and only if $G$ has an odd matching $M$ such that
every $2$-sided (resp., $1$-sided) cycle of the dual $(G\cup M)^*$ has even (resp., odd) length.
\end{thm}

\begin{Proof}
By Theorem~\ref{tm:good ori for Eule}, it suffices to show that $G$ has a better orientation if and only if $G$ has an odd matching $M$ such that $G\cup M$ has a good orientation.

Suppose that $G\cup M$ has a good orientation $O$ for an odd matching $M$ of $G$, and let $O'$ be the orientation of $G$ in which each edge of $G$ is directed in the same way as in $O$.
Every even vertex of $G$ has the same half-edges with the same types in $G_{O'}$ as in $(G\cup M)_O$, and hence has the alternate property.
Let $x$ be an odd vertex of $G$.
By (M1), the edge of $M$ at $x$ enters $x$ through a corner $c_x$ of $G$ at $x$, and hence its half-edge at $x$ lies between the two half-edges of $c_x$ along $\gamma_x$, and the other corners of $G$ at $x$ are also corners of $G\cup M$ at $x$.
Since $x$ has the alternate property in $(G\cup M)_O$, the two half-edges of $c_x$ have the same type, and the other corners at $x$ are directed.
Hence $c_x$ is the unique undirected corner at $x$ in $G_{O'}$, and $O'$ is a better orientation of $G$.

Conversely, suppose that $O$ is a better orientation of $G$.
Let $f$ be a face of $G$, and let $W_f$ be the boundary walk of $f$.
Each corner of $f$ consists of the half-edges $h^+_i$ and $h^-_{i+1}$ of $W_f$ for some index $i$, and it is undirected if and only if $W_f$ has a sink or a source at $i$.
By Proposition~\ref{pro:undirected}, the number of undirected corners of $f$ is even, and if it is positive, then those with incoming half-edges and those with outgoing half-edges appear alternately along $W_f$.
We join them in consecutive pairs by new edges in $f$ without crossings, and direct each new edge from the corner with incoming half-edges to the one with outgoing half-edges.
Since each odd vertex has exactly one undirected corner and each even vertex has none, doing this for all faces of $G$ yields an odd matching $M$ of $G$.
Let $O'$ be the orientation of $G\cup M$ in which each edge of $G$ is directed in the same way as in $O$ and each edge of $M$ is directed as above.
In $(G\cup M)_{O'}$, the new half-edge at each odd vertex $x$ has the type different from those of the two half-edges of the undirected corner at $x$, and hence every vertex of $G\cup M$ has the alternate property.
Therefore, $O'$ is a good orientation of $G\cup M$.
\end{Proof}

On the sphere, every cycle is $2$-sided and the dual of an Eulerian graph on the sphere is bipartite.
Hence, Theorem~\ref{th:better} yields the following.

\begin{cor}\label{cor:sphere}
A graph $G$ embedded on the sphere has a better orientation if and only if $G$ has an odd matching.
\end{cor}

The existence of a good orientation does not imply that of a better orientation, even on the sphere.

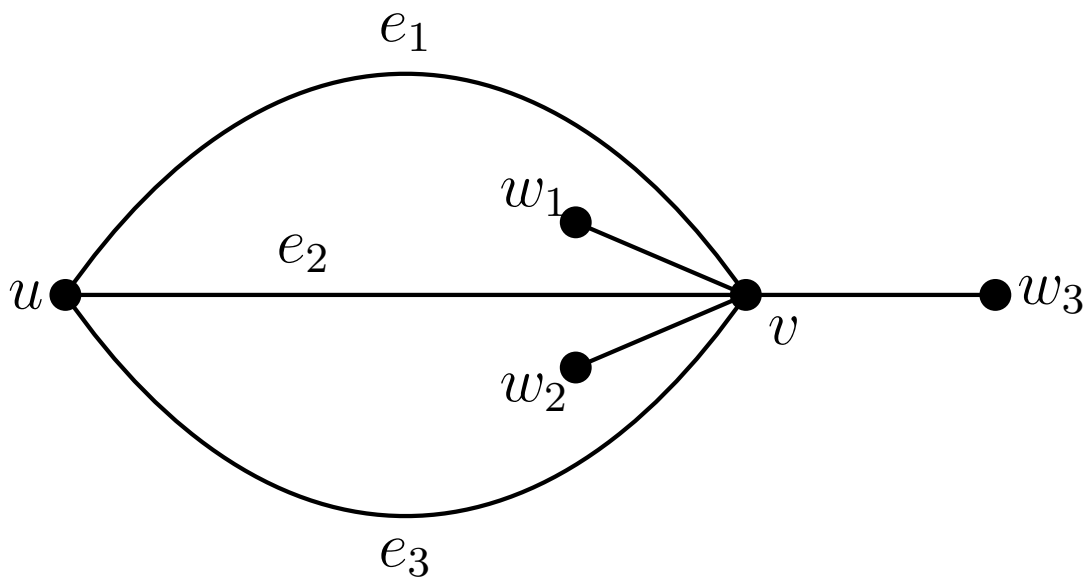
\begin{figure}[t]
\centering
\begin{tikzpicture}[scale=1.5,line cap=round]
\coordinate (u) at (0,0); \coordinate (v) at (3,0);
\coordinate (w1) at (2.25,0.32); \coordinate (w2) at (2.25,-0.32); \coordinate (w3) at (4.1,0);
\draw[thick] (u) .. controls (0.9,1.3) and (2.1,1.3) .. (v) node[pos=0.5,above] {$e_1$};
\draw[thick] (u) -- (v) node[pos=0.35,above] {$e_2$};
\draw[thick] (u) .. controls (0.9,-1.3) and (2.1,-1.3) .. (v) node[pos=0.5,below] {$e_3$};
\draw[thick] (v) -- (w1); \draw[thick] (v) -- (w2); \draw[thick] (v) -- (w3);
\foreach \p in {u,v,w1,w2,w3} \fill (\p) circle (2pt);
\node[left] at (u) {$u$}; \node[below right] at (v) {$v$};
\node[anchor=south east,inner sep=1pt] at (w1) {$w_1$}; \node[anchor=north east,inner sep=1pt] at (w2) {$w_2$}; \node[right] at (w3) {$w_3$};
\end{tikzpicture}
\caption{A graph on the sphere having a good orientation but no better orientation}
\label{fig:goodnotbetter}
\end{figure}

\begin{ex}\label{ex:good not better}
Let $G$ be the graph on the sphere shown in Fig.~\ref{fig:goodnotbetter}, i.e., the graph with vertices $u$, $v$, $w_1$, $w_2$, $w_3$ and edges $e_1,e_2,e_3$ joining $u$ and $v$ and edges $vw_1,vw_2,vw_3$,
embedded so that the three edges $e_1,e_2,e_3$ divide the sphere into three regions and $w_h$ lies in the region between $e_h$ and $e_{h+1}$ (indices modulo $3$).
Then $V_e(G)=\{v\}$ with $\deg(v)=6$, and $V_o(G)=\{u,w_1,w_2,w_3\}$.
Since $G[V_e(G)]$ has no cycles, $G$ is even-flanked, and hence $G$ has a good orientation by Theorem~\ref{th:good ori}.
On the other hand, along $\gamma_v$ the half-edges of $e_1,e_2,e_3$ at $v$ occupy every other position, and hence in any good orientation they have the same type.
Then the half-edges of $e_1,e_2,e_3$ at $u$ also have the same type, so all three corners at $u$ are undirected, and $u$ does not have the semi-alternate property.
Thus $G$ has no better orientation.
This also follows from Corollary~\ref{cor:sphere}: $G$ has exactly three faces, and the boundary of the face containing $w_h$ contains no odd vertex other than $u$ and $w_h$, so the odd vertices $w_1,w_2,w_3$ cannot be matched as required in (M1) and (M3).
\end{ex}

Theorem~\ref{th:better} characterizes better orientations, but its condition involves the choice of an odd matching $M$, and the number of odd matchings may be exponential in the number of vertices.
On the other hand, Theorem~\ref{th:good ori} characterizes good orientations by a condition on $G$ itself.
This leads to the following problem, which will be the next research in this line.

\begin{prob}
Characterize graphs embedded on closed surfaces having better orientations in terms of the graphs themselves, without choosing an odd matching.
In particular, can one decide in polynomial time whether a given graph on a closed surface has a better orientation?
\end{prob}

\end{document}